\documentclass[11pt,letterpaper]{article}
\usepackage[margin=1in,footskip=25pt]{geometry}
\usepackage[T1]{fontenc}
\usepackage{lmodern,amsmath,amssymb,amsthm,microtype}
\usepackage[hidelinks,bookmarksopen=true,bookmarksopenlevel=1,hypertexnames=false]{hyperref}
\hypersetup{pdftitle={Irregularity strength: A proof of the (generalized) Faudree--Lehel conjecture},pdfauthor={Kecai Deng},pdfkeywords={irregularity strength, edge weighting, minimum degree}}
\newtheorem{theorem}{Theorem}[section]
\newtheorem{lemma}[theorem]{Lemma}
\newtheorem{corollary}[theorem]{Corollary}
\theoremstyle{definition}
\newtheorem{conjecture}[theorem]{Conjecture}
\theoremstyle{plain}
\newcommand{\E}{\mathbb E}
\newcommand{\Prb}{\mathbb P}
\newcommand{\Var}{\operatorname{Var}}
\newcommand{\ind}{\mathbf{1}}
\newcommand{\eps}{\varepsilon}
\allowdisplaybreaks[2]
\makeatletter
\renewcommand\paragraph{\@startsection{paragraph}{4}{\z@}%
    {2.3ex \@plus .6ex \@minus .2ex}{-1em}{\normalfont\normalsize\bfseries}}
\makeatother
\newcommand{\papertitle}{Irregularity strength: A proof of the (generalized) Faudree--Lehel conjecture}
\title{Irregularity strength: A proof of the (generalized) Faudree--Lehel conjecture}
\author{Kecai Deng}
\date{}
\numberwithin{equation}{section}
\begin{document}
\setlength{\abovedisplayskip}{8pt plus 2pt minus 4pt}
\setlength{\belowdisplayskip}{8pt plus 2pt minus 4pt}

{\centering
{\LARGE\bfseries\papertitle\par}
\vspace{10pt}
{\large Kecai Deng\par}
\vspace{5pt}
{\small School of Mathematical Sciences, Huaqiao University, Quanzhou 362000, Fujian, PR China\par}
\vspace{3pt}
{\small\ttfamily\href{mailto:kecaideng@126.com}{kecaideng@126.com}\par}}
\vspace{4pt}
\begin{abstract}
The irregularity strength $s(G)$ is the least positive integer $k$ for which the edges of
$G$ can be weighted with integers from $1$ to $k$ so that all vertex
sums are distinct. We prove that $s(G)\le n/\delta+C$ for every simple
graph of order $n$ and minimum degree $\delta\ge1$ with no isolated
edge, where $C$ is an absolute constant. This settles the generalized
Faudree--Lehel conjecture and, in particular, the original conjecture
for regular graphs.

The proof arranges the possible sums in rows. By interchanging ranks
in a random spanning subgraph, we obtain a fourth-moment bound that controls
cumulative row counts simultaneously, without any restriction on the maximum degree.
We then adjust weights on disjoint stars. Moving a center to the
next row changes just one of these cumulative counts.
\end{abstract}

\section{Introduction}\label{sec:intro}
We consider finite simple graphs. Let $G$ have order $n$, minimum
degree $\delta\ge1$ and no isolated edge (that is, no component
isomorphic to $K_2$). An edge weighting $w$ of $G$ is \emph{irregular}
if the sums $\sigma_w(v)=\sum_{e\ni v}w(e)$ are pairwise distinct, even across
components. The \emph{irregularity strength} $s(G)$, introduced by
Chartrand et al.~\cite{Char}, is the least $k$ for which $G$ admits
an irregular weighting with weights in $\{1,\ldots,k\}$.

Irregularity strength led to a number of questions about edge
weightings~\cite{MPS,PW}. Karo\'nski, {\L}uczak and Thomason~\cite{KLT}
conjectured that weights $1,2,3$ suffice to distinguish adjacent vertices,
as proved by Keusch~\cite{Keusch}.
Bartnicki, Grytczuk and Niwczyk~\cite{BGN} proposed the list 1-2-3
conjecture, in which each edge has its own list of three real numbers.
Wong and Zhu~\cite{WZ} also allowed a prescribed real offset at each
vertex in their $(1,3)$-choosability conjecture. They introduced total
weight choosability independently of Przyby{\l}o and Wo\'zniak~\cite{PWo}.

Distinguishing all vertices can require many more weights.
In a $d$-regular graph all sums lie between $d$ and $kd$, so
$s(G)\ge1+\lceil(n-1)/d\rceil$. In 1987 Faudree and Lehel~\cite{FL}
conjectured that $s(G)-n/d$ is bounded above by an absolute constant.
For general graphs, Kalkowski, Karo\'nski and Pfender~\cite{KKP}
proved $s(G)\le6\lceil n/\delta\rceil$. Przyby{\l}o and Wei~\cite{PW}
improved this to $s(G)\le n/\delta+O_\varepsilon(1+n/\delta^{1+\varepsilon})$
for each fixed $0<\varepsilon<1/4$. The additive error is then bounded
for $\delta\ge n^\beta$ with fixed $\beta>4/5$. We prove the generalized
conjecture stated in~\cite{PW} for every $\delta\ge1$.

\begin{theorem}[Generalized Faudree--Lehel conjecture]\label{thm:main}
There is an absolute constant $C$ such that every simple graph $G$
of order $n$ and minimum degree $\delta\ge1$ with no isolated edge satisfies
\[
                          s(G)\le \frac n\delta+C .
\]
\end{theorem}
\begin{corollary}[Faudree--Lehel conjecture]\label{cor:FL}
With the same constant $C$, every simple $d$-regular graph $G$ of order $n$ with $d\ge2$ satisfies
\[
                         s(G)\le \frac nd+C .
\]
\end{corollary}

\begin{samepage}
How evenly can we distribute the sums using just two weights?
In a $d$-regular graph, weights $1$ and $2$ give $\sigma_w(v)=d+d_H(v)$,
where $H$ consists of the edges of weight $2$ on the full vertex set.
Alon and Wei~\cite{AW} conjectured that $H$ can be chosen so that
the frequency of each degree from $0$ to $d$ differs from $n/(d+1)$
by at most two. Ma and Xie~\cite[Section~5]{MX} proposed a stronger
version for regular multigraphs without two-vertex components and
showed that it would imply the Faudree--Lehel conjecture.
\par\end{samepage}

\paragraph*{The idea of the proof.}
Put $d=\delta$, $d_v=d_G(v)$ and $x=n/d$. We arrange the residues of
suitably scaled sums in $d$ rows of capacity $x+O(1)$. Let $N_i$ count
the vertices in rows $0,\ldots,i-1$. Moving a vertex from row $i-1$
to row $i$ decreases $N_i$ by one and leaves all other prefix counts
unchanged. Each excess therefore tells us how many vertices to move.

Consider $K_{d,m}$ with $m\gg d$. In the model of Frieze et al.~\cite{FG}
each vertex receives an independent uniform label in $[0,1]$. We keep
an edge if its labels sum to more than one. A single label can then
affect all $m$ degrees on the larger side, and a matching covers at most
$2d$ vertices.

We use each label on at most $2d-1$ incidences. Swapping a label with
a threshold controls the fourth moment of the largest prefix error
(Lemma~\ref{lem:rank}). We adjust weights on the stars of a minimal
edge cover. A two-edge star lets us advance its center by one row
without changing either leaf's row. A single edge puts both ends
in any chosen column. Small changes along a forest separate equal sums.

To see how much room we have, we prescribe some sums by minimizing
a quadratic function. Exchanging two boundary values gives a lower
bound on the gaps between the remaining sums. With Lemma~\ref{lem:rank}
this yields
\[
 s(G)\le\sum_v\frac1{\min(d_v,2d)}+O(1+n/d^2)
 \qquad\text{(Lemma~\ref{lem:dense}).}
\]
If $s(G)-x$ and $d$ both tend to infinity, then $\sqrt n=o(x)$ and
$\sum_v\min(d_v-d,d)=O(n)$. Thus the $O(\sqrt n)$ error is small compared
with a row, and few vertices have large excess degree.

Sections~\ref{sec:table}--\ref{sec:pairs} implement this construction
when we can find enough stars. Otherwise most edges of a minimal
spanning subgraph of minimum degree $d$ meet a small set. We then
fill an interval from both ends (Section~\ref{sec:few}). For fixed $d$
we use the extra capacity at vertices of higher degree
(Section~\ref{sec:slack}) and treat all $d$-regular components together
so that the additive error occurs only once (Section~\ref{sec:regular}).

\section{Cumulative degree counts}\label{sec:rank}
In the model of Frieze et al.~\cite{FG}, see \cite{FLP,HHW} for
single degrees and \cite[Lemma~3.1]{MPS} for prefixes and long intervals
in regular graphs. We bound a maximum over all intervals and allow
both shifts and the set of vertices counted to depend on the labels.
For instance, in Section~\ref{sec:pairs} a star center can determine
which leaves we count.

Write $\ind_{\mathcal A}$ for the indicator of $\mathcal A$ and $z_+=\max(z,0)$.
\begin{lemma}\label{lem:rank}
At each vertex $v$ of a simple graph $J$, designate some incidences
as \emph{primary} and the rest as \emph{extra}. Assign a common label
$U_v$ to the primary incidences at $v$ and a separate label to each
extra incidence. Sample all labels independently and uniformly from
$[0,1]$. In the spanning subgraph $J'$ keep precisely the edges whose labels sum to more than one.

Write $m_v-1$ for the number of primary incidences at $v$.
Let $n,d$ be positive integers, put $x=n/d$, and suppose $m_v\le2d$ for all $v$.
Fix a set $A$ of at most $n$ vertices and an integer $M$ such that
$d/2\le m_v\le M\le2d$ for $v\in A$. For $B\subseteq A$ and integer
shifts $t_v$, put
\[
 R_v=(d_{J'}(v)+t_v)\bmod M,\qquad
 Z_I=\sum_{v\in B}\left(\ind_{\{R_v\in I\}}-\frac{|I|}{m_v}\right).
\]
For each $v\in A$, membership in $B$ and the shift $t_v$ may depend
only on a fixed set of labels unused on edges incident with $v$.
Each label may occur in these sets for at most $b_0$ vertices,
and each $t_v$ has at most $b_0$ possible values.

Let $W$ consist of $h$ consecutive residues modulo $M$, $1\le h\le M$.
Over cyclic intervals $I\subseteq W$,
\[
             \E\max_I (Z_I)_+^4=O(xh+(xh)^2).
\]
If $m_v=M$ on $A$, the same bound holds with $|Z_I|$ in place of
$(Z_I)_+$. The implicit constants depend only on $b_0$.
\end{lemma}

\begin{proof}
\emph{Interchanging ranks.}
For a primary incidence at $v$ with opposite label $Y$, the threshold
is $1-Y$. The number of retained primary incidences at $v$ is the
rank of $U_v$ among these thresholds and $U_v$, starting at zero.
Since $J$ is simple, the $m_v$ variables are independent uniforms,
independent also of the number of retained extra incidences at $v$.

Let $\mathcal T_v$ consist of the identity and the interchanges
$(U_v,Y)\mapsto(1-Y,1-U_v)$ for the primary incidences, fixing all
other labels. These measure-preserving involutions leave the extra
count, membership and shift at $v$ unchanged. Almost surely the $m_v$ images
of a sample realize each rank exactly once, since each threshold
in turn trades places with $U_v$.

For $S\subseteq A$ of size $1\le a\le4$ and arbitrary residue
sets $I_v$, we claim that
\begin{equation}\label{eq:joint}
 \Prb(R_v\in I_v\ \forall v\in S)
       =O\left(\prod_{v\in S}\frac{|I_v|}{d}\right).
\end{equation}
First take deterministic shifts and choose $v\in S$. Average the event indicator over
the identity and swaps at $v$ with neighbors outside $S$. There are
at least $\max(1,m_v-a+1)\ge m_v/a$ choices, of which at most $|I_v|$
succeed at $v$ since $m_v\le M$.
At any $u\in S\setminus\{v\}$ only edges to the two vertices
in the swap can change. Thus the original residue must be within
cyclic distance two of $I_u$. We obtain a factor $a|I_v|/m_v$ times
the probability of these remaining conditions. Each enlarged set has
size at most $5|I_u|$, so induction gives \eqref{eq:joint}. For random
shifts take a union bound over at most $b_0^a$ deterministic tuples,
without conditioning on their selection.

\emph{The fourth moment for one interval.}
Put $\mu=x|I|$, $X_v=\ind_{\{v\in B,\,R_v\in I\}}$,
$N=\sum_{v\in A}X_v$, and take $Z=(Z_I)_+$ in general and
$Z=Z_I$ when $m_v=M$ on $A$. A bar denotes the uniform average over
$T\in\mathcal T_v$. The rank calculation gives
\[
 \overline{X_v\circ T}\le\ind_{\{v\in B\}}|I|/m_v,\qquad
 Z_I\le\sum_{v\in A}\big(X_v-\overline{X_v\circ T}\big),
\]
with equality in the signed case. Multiply the second relation by $Z^3$
(nonnegative in the one-sided case). Since $Z_I Z^3=Z^4$, a change
of variables by each involution gives
\[
 \E Z^4\le\sum_{v\in A}\overline{\E X_v\big(Z^3-(Z\circ T)^3\big)}.
\]

For fixed $T\in\mathcal T_v$ put $D_T=|Z-Z\circ T|$. We claim that
$\E X_v D_T^3=O(|I|/d)$. The two vertices of the swap and at most
$2b_0$ others whose membership or shifts may change contribute $O(1)$,
since $|I|/m_u\le4$ and taking the positive part is a contraction.
Each changed label occurs on at most $2d-1$ incidences.
At each of the $O(d)$ other vertices affected, at most two edges
change. Thus an indicator can change only if the original residue
lies within cyclic distance two of an endpoint of $I$.
Cubing this bound gives $O(d^j)$ terms with $j$ distinct such vertices,
$0\le j\le3$. After multiplication by $X_v$ each has expectation
$O(|I|/d^{j+1})$ by \eqref{eq:joint}.

Write $u=\|Z\|_4$. The cubic difference is $O(|Z|^2D_T+D_T^3)$.
The claim gives $\sum_v\overline{\E X_v D_T^3}=O(\mu)$.
Applying H\"older's inequality with weights $X_v$ to the mixed term,
then using $N\le |Z|+2\mu$, yields
\[
 u^4=O\big(\mu^{1/3}(\E N|Z|^3)^{2/3}+\mu\big)
     =O\big(\mu^{1/3}u^{8/3}+\mu u^2+\mu\big).
\]
Young's inequality with exponents $(3,3/2)$ and $(2,2)$ absorbs
the first two terms at costs $O(\mu)$ and $O(\mu^2)$, respectively.
Hence $u^4=O(\mu+\mu^2)$.

\emph{Passing to the maximum.}
Put $H=xh$ and let $N_I$ be the count before centering. For $I\subseteq I'$,
$|Z_I|\le\max(N_{I'},2x|I'|)\le(Z_{I'})_++2x|I'|$.
Taking $I'=W$ suffices for $H<1$. Otherwise bisect $W$ as evenly as possible
down to level $r=\lceil\log_2\min(h,H)\rceil$, discarding empty blocks.
At level $i$ there are at most $2^i$ blocks of length at most $3h/2^i$.
The fourth moment of the largest block error (positive part or
absolute value) is at most the sum of the individual bounds, hence
$O(H+H^2 2^{-i})=O(H^2 2^{-i})$ since $2^i\le2H$.

Cut the circle at the start of $W$. Each $I$ splits into at most
two intervals. At each level they contain at most four maximal whole
blocks, since the parent of such a block crosses an endpoint unless
the block is $W$. At the last level at most two partial blocks remain.
For $x\ge1$ all last blocks are singletons. For $x<1$ each satisfies
$x|I'|\le x\lceil h/2^r\rceil\le1+x$, so the partial blocks cost
at most a constant in addition to their whole-block errors. Thus by
subadditivity and Minkowski's inequality the maximal error has $L^4$
norm $O(1+\sqrt H\sum_{i\ge0}2^{-i/4})=O(\sqrt H)$.
\end{proof}

\emph{Sharpness.}
In the original model take $M=d=D=\Delta(J)+1\ge2$, all incidences
primary, $A=B$ any $n$ vertices of maximum degree and all shifts zero.
For $W=[0,h)$ the order $H+H^2$, $H=nh/D$, is sharp even for the
positive part. Put $k=\min(h,\lfloor D/2\rfloor)$, $Y=Z_{[0,k)}$ and
$\mu=nk/D\in[H/3,H]$. The prefix indicators are decreasing in all
labels, so Harris's inequality gives $\E Y^2\ge\mu(1-k/D)\ge\mu/2$.
If $\mu\le1/2$, then $(Y_+)^4\ge(Y+\mu)/16$ since $Y+\mu$ is a
nonnegative integer. For $\mu\ge1/3$, the lemma and H\"older's
inequality give $\|Y\|_2^3\le\|Y\|_1\|Y\|_4^2=O(\mu)\|Y\|_1$,
so $\E Y_+=\E|Y|/2=\Omega(\sqrt\mu)$ and $\E(Y_+)^4\ge(\E Y_+)^4=\Omega(\mu^2)$.
Taking $h=D$ gives $\E\max_{k\le D}|Z_{[0,k)}|=\Theta(\sqrt n)$.

\section{Prescribing and separating weighted degrees}\label{sec:excess}
We prescribe some sums and separate the others by gaps that survive rounding.

\begin{lemma}\label{lem:round}
Let $w$ be a real edge weighting of a simple graph $G$ and let $G[B]$
be bipartite. Each weight can be rounded to its floor or ceiling so
that the new weighting $w'$ preserves all integral sums on $B$ and
satisfies $-1<\sigma_{w'}(v)-\sigma_w(v)\le1$ at every vertex $v$.
\end{lemma}
\begin{proof}
We adapt the argument of Alon and Wei~\cite[Lemma~4.1]{AW}. Constrain
each weight and sum between its original floor and ceiling. At an
extreme point of this polytope the $f$ columns of the unsigned incidence
matrix for fractional edges are independent on the $t$ tight vertex
rows meeting them. Otherwise a small perturbation in either direction
would preserve feasibility. Hence $f\le t$. Each of these rows has integral
sum, so meets at least two fractional edges. Thus $2t\le2f$, forcing
the fractional edges to form disjoint cycles of tight vertices.
Alternating signs on an even cycle would give a dependence. On each odd cycle consecutive fractional parts sum to one, so all
are $1/2$. Start at a vertex outside $B$ and round alternately.
Only its sum changes, by $+1$ or $-1$. If its original sum was
fractional, move to the other endpoint of its allowed interval.
Otherwise increase the sum by one.
\end{proof}

\paragraph*{An exchange inequality.}
Let $T$ be the graph of adjustable edges, possibly with isolated vertices.
Write $c$ for the current sums, including any fixed offsets. Choose
$S$ meeting every component of $T$. We prescribe sums $b$ on
$B=V(T)\setminus S$ and seek to separate the sums on $S_0\subseteq S$.
Set $b|_S=0$. Fix $\tau>0$ and assign $0,\tau,\ldots,(|S_0|-1)\tau$
to the coordinates of $h$ on $S_0$ in some order, with $h=0$ on
$S\setminus S_0$. Following the idea of Bang's lemma~\cite[Lemma~3]{Ball},
choose the order that maximizes
\[
 \min_{h_B}\Phi(h),\qquad
 \Phi(h)=(c-b)^{\mathsf T}h+\tfrac12\sum_{uv\in E(T)}(h_u+h_v)^2 .
\]
The quadratic part is positive definite on vectors vanishing on $S$,
since opposite values along every edge would force all entries to vanish.
At the unique minimizer for the chosen order, add $h_u+h_v$ to the
weight of $uv$. The resulting sums $\sigma$ satisfy
$\sigma-b=\nabla\Phi(h)$, so $\sigma=b$ on $B$.

For $i,j\in S_0$ with $a=h_i-h_j>0$, swap these entries and minimize
again, obtaining $h-ar$. Subtracting the two optimality equations on
$B$ yields
\[
 r|_S=e_i-e_j,\qquad
 r_v=-\frac1{d_T(v)}\sum_{u\in N_T(v)}r_u \quad (v\in B).
\]
Our choice of the order gives $\Phi(h-ar)\le\Phi(h)$. Expanding and
using $r^{\mathsf T}\nabla\Phi(h)=\sigma_i-\sigma_j$, we obtain
\begin{equation}\label{eq:exchange}
 \sigma_i-\sigma_j\ge \tfrac a2\sum_{uv\in E(T)}(r_u+r_v)^2 .
\end{equation}
Suppose $B=\varnothing$ and the vertices of $S_0$ have degree at least
$d\ge1$ and lie on no isolated edge of $T$. The energy is then
$d_T(i)+d_T(j)-2\ind_{\{ij\in E(T)\}}\ge d$, using the exclusion for $d=1$.
With $\tau=4/d$ the gaps are at least two and $0\le h_v\le4|S_0|/d$.
Rounding the additions by Lemma~\ref{lem:round} changes each sum by
an amount in $(-1,1]$, so the gaps stay positive and the integer
additions lie in $[0,\lceil8|S_0|/d\rceil]$.

\begin{lemma}\label{lem:dense}
Let $G$ be a simple graph of order $n$ and minimum degree $d\ge1$
with no isolated edge. Write $d_v=d_G(v)$. Then
\[
 s(G)\le\sum_{v\in V(G)}\frac{1}{\min(d_v,2d)}+O(1+n/d^2),
\]
where the implied constant is absolute.
\end{lemma}
\begin{proof}
We reserve multiples of a prime $q$ for $S$ and prescribe distinct
nonmultiples elsewhere.

Put $x=n/d$ and fix a sufficiently large absolute constant $t$.
If $\min(d,x)<100t^3$, starting at weight one and using the preceding
additions gives $s(G)\le1+\lceil8x\rceil=O_t(1+n/d^2)$. Otherwise
put $k=\lceil t^2(1+d/x)\rceil\le d/10$. By Bertrand's postulate
choose a prime $d/(2tk)\le q\le d/(tk)$.
Since $t^2\max(1,d/x)\le k\le3d/(100t)$, we have
$5\le q\le\min(d,x)/t^3$.

\emph{Adjustable edges.}
Maximize $\sum_{v\notin S}\min(k,\rho_v)-d|S|/3$ over $S$,
where $\rho_v=|N(v)\cap S|$. Comparing with the empty set gives
$|S|\le3xk$. Split $B=V\setminus S$ into $P=\{v\in B:\rho_v<k\}$
and $Q=B\setminus P$. Adding $v\in B$ would gain one for each
neighbor in $P$ and cost $\min(k,\rho_v)+d/3$, so $v$ has at most
$d/3+k$ neighbors in $P$. Deleting $s\in S$ would save $d/3$ and
lose one for each neighbor in $B$ with $\rho_v\le k$, apart from
a possible gain at $s$. Hence there are at least $d/3$ such neighbors.

Reserve in $T$ any $\min(k,\rho_v)$ edges from each $v\in B$ to $S$.
In each of $k$ rounds match the vertices of $P$ still of degree below
$k$ in $T$ into $Q$ on unused edges and add the matching. Each such
vertex has all its edges to $S$ in $T$, hence at least
$d-(d/3+k)-(k-1)>2d/3-2k$ available neighbors in $Q$. Each vertex
of $Q$ has at most $d/3+k$ neighbors in $P$. Counting incidences gives Hall's condition since
$2d/3-2k\ge d/3+k$. Every $s\in S$ keeps all its edges to the
neighbors counted in the deletion argument. Thus $T$ has degrees
in $[k,2k]$ on $B$ and at least $d/3$ on $S$, with $T[B]$ bipartite.
Every vertex in $Q$ has $k$ neighbors in $S$ and every vertex in $P$
has a neighbor in $S$ or $Q$. In particular each component meets $S$
and contains at least $d/3$ vertices of $B$.

\emph{Targets.}
For $v\in B$ put $m_v=\min(d_v,2d)-d_T(v)+1$.
Set $\alpha=\sum_{v\in B}1/m_v$, $\lambda=q/(q-2)$ and
$X=\lceil\lambda\alpha\rceil$. Since $(n-3xk)/(2d)\le\alpha\le n/(d-2k)$, we have
\[
 x/3\le X\le3x,\qquad
 X\le\sum_v 1/\min(d_v,2d)+O(1+nk/d^2+x/q).
\]
Indeed each reciprocal changes by $O(k/d^2)$ on passing to $m_v$,
and $\lambda-1=O(1/q)$. The error is $O_t(1+n/d^2)$ since
$x/q\le2tkx/d$ and $k=O_t(1+d/x)$.

Include $d_v$ in each sum to allow for adding one to every weight
at the end. Give weight $X/2$ to $T$. In $J=G-E(T)$ make $m_v-1$
incidences primary at each $v\in B$ and none elsewhere.
Give weight $X$ to $J'$ and zero to the rest of $J$. For the resulting
sums $c_v$, $\lfloor c_v/X\rfloor$ is a deterministic translate of
$d_{J'}(v)$. Since $d/2\le m_v\le2d$ on $B$, Lemma~\ref{lem:rank} with
$A=B$, $M=2d$ and $W$ the full residue set gives an outcome with
at most $\alpha(w/X+2)+O(\sqrt n)$ sums of $B$ in every interval of
length $w$. Indeed the floors occupy at most $w/X+2$ consecutive
positions. If this number exceeds $M$, use $M\alpha\ge|B|$.

Order $B$ by $c_1\le\cdots\le c_{|B|}$ and put
$p_i=\max_{j\le i}(c_j+\lambda(i-j))$. Then $p_{i+1}-p_i\ge\lambda$. The count on $[c_j,c_i]$
and $X\ge\lambda\alpha$ give $0\le p_i-c_i\le\lambda(2\alpha+O(\sqrt n))$.
For $b_i$ allow all values in $q\lfloor p_i/q\rfloor+\{1,\ldots,q-1\}$.
Each half-open interval $[jq,(j+1)q)$ contains at most $q-2$
of the $p_i$, since $(q-2)\lambda=q$. Thus any two target sets
are equal or disjoint, and each has a spare value. In all cases
$|b_i-c_i|\le C_0(x+d)$ with $C_0$ independent of $t$, since the
shifts are deterministic, $\lambda\le5/3$, $q\le d$, $\alpha\le2x$
and $\sqrt n\le(x+d)/2$.

\emph{Congruences.}
The fixed contribution at $v$ is the integer
$F_v=c_v-\tfrac X2d_T(v)=d_v+X d_{J'}(v)$. Set $b_s=0$ on $S$.
We choose distinct targets on $B$ so that an integer weighting $z$ on $T$
satisfies $\sigma_z(v)\equiv b_v-F_v\pmod q$ everywhere.
On each component of $T$ use a spanning tree with alternating signs,
setting $z=0$ off the tree. By leaf elimination the only condition is
that the signed sum of $b_v-F_v$ vanish modulo $q$ on each tree.

In each tree reserve $q-1$ vertices of $B$ of one sign, possible
since $d/3\ge2q$. Assign distinct targets to the unreserved vertices
first. Process the trees in turn. For each set needed by $a>0$ reserved vertices of the current tree,
take $a+1$ available values. Omitting one gives $a+1$ distinct sums
modulo $q$. The common sign and $1+\sum a=q$ give all residues by
Cauchy--Davenport. Each choice leaves a spare in every set.

\emph{Separation and rounding.}
Apply \eqref{eq:exchange} with $S_0=S$ and $\tau=12q/d$.
Then $\|h_S\|_\infty\le36x/t$ by $|S|\le3xk$.
To control the extension to $B$, suppose
\[
 \left|d_T(v)g_v+\sum_{u\in N_T(v)\cap B}g_u\right|\le kD
                      \qquad(v\in B).
\]
Put $R=\|g_B\|_\infty$. On $Q$ at least half the edges go to $S$,
so $|g_v|\le D+R/2$. On $P$ all neighbors in $B$ lie in $Q$, giving
$|g_v|\le 2D+R/2$. Thus $R\le4D$.
For $h$ take $D=C_0(x+d)/k+\|h_S\|_\infty$, as each vertex of $B$
has at most $k$ edges to $S$ in $T$. For $r$ take $D=1/k$ since
the two boundary values $1,-1$ cancel at common neighbors. The
edges at $i,j$ alone therefore give energy at least
$(2d/3)(1-4/k)^2\ge d/2$, so gaps on $S$ are at least $3q$.

For the new weights $f$ on $T$ we have
$\sigma_f(v)=b_v-F_v\equiv\sigma_z(v)\pmod q$ on $B$.
Round $(f-z)/q$ to $y$ by Lemma~\ref{lem:round}, preserving its
integral sums on $B$. The total sums $F_v+\sigma_{z+qy}(v)$ are then
the prescribed targets on $B$ and multiples of $q$ on $S$. The latter
remain distinct since each changes by at most $q$.
As $(x+d)/k\le x/t^2$, each weight on $T$ differs from $X/2$ by at most
\[
 2\|h\|_\infty+q\le(8C_0/t^2+288/t+1/t^3)x<X/2
\]
for large $t$. Adding one throughout gives weights in $[1,X+1]$.
\end{proof}

\section{The reduction and the grid of sums}\label{sec:table}
If Theorem~\ref{thm:main} fails, take a sequence of graphs $G_0$
of order $N$ and minimum degree $d$ with $s(G_0)-N/d\to\infty$.
Lemma~\ref{lem:dense} forces $N\to\infty$, and Nierhoff's bound
$s(G_0)\le N-1$ for $N\ge4$~\cite{N} excludes $d=1$.
Pass to a subsequence with $d\to\infty$ or $d\ge2$ fixed.

If $d\to\infty$, put $G=G_0$, $n=N$, $K=0$ and $d_v=d_G(v)$. By Lemma~\ref{lem:dense}
and $1/d-1/\min(d_v,2d)\ge\min(d_v-d,d)/(2d^2)$,
\[
 s(G)-n/d+\frac{1}{2d^2}\sum_v\min(d_v-d,d)=O(1+n/d^2).
\]
Thus $n/d^2\to\infty$ and the sum is $O(n)$.

For fixed $d$, remove all $d$-regular components, leaving a graph $G$ of order
$n$ with all degrees at least $d$. In Section~\ref{sec:regular} we weight
their union
irregularly with maximum weight $K\le(N-n)/d+O_d(1)$, taking $K=0$
if none were removed. All removed sums are at most $dK$.

Put $x=n/d$ and $d_v=d_G(v)$. In either case we seek distinct sums
above $dK$ on $G$ with weights at most $K+x+O(1)$, uniformly in $K$.
For bounded $n$ start at $K+1$ and use the integer additions following
\eqref{eq:exchange} with $S_0=V(G)$. We may therefore take $n\to\infty$.

Let $h$ count vertices with $d_v>d$. For fixed $d$ pass to a
subsequence where $h/n$ converges. A positive limit is handled in
Section~\ref{sec:slack}. Otherwise $G$ has at most $h=o(n)$ components.
This leaves two cases for Sections~\ref{sec:many}--\ref{sec:few}.

\smallskip
\noindent\textup{(G)}\enspace $d\to\infty$, $K=0$, $d=o(x)$ and
$\sum_v\min(d_v-d,d)=O(n)$.\par
\noindent\textup{(F)}\enspace $d\ge2$ is fixed, $h=o(n)$ and $G$ has $o(n)$ components.
\smallskip

Both give $\sqrt n=o(x)$. Constants in (G) are absolute and those in (F)
may depend on $d$.

\paragraph*{Where the edges lie.}
Take an edge-minimal spanning subgraph $P$ of minimum degree at least
$d$. Write $D_v=d_P(v)$, $H=\{v:D_v\ge3d\}$ and $B=V(G)\setminus H$.
Every edge of $P$ has an end of degree $d$ in $P$. Moreover, $P$ has
$o(n)$ components. In (G) each has order at least $d+1$. In (F) each
component created by deleting edges contains an endpoint of a deleted
edge, hence a vertex counted by $h$.

Write $e_J(X)$ for the number of edges of $J$ within $X$, $e_J(X,Y)$
for the number between disjoint sets $X,Y$, and $d_J(v,X)$ for the
number of neighbors of $v$ in $X$. Set $\beta=1/2000$.
If $e_P(B)<\beta nd$, at most a $2\beta$ fraction of the edges of $P$ miss
$H$, and we use Section~\ref{sec:few}. Otherwise the grid below needs
only this edge count and (G) or (F). In particular it applies to
the regular graphs with $o(n)$ components in Section~\ref{sec:regular}.

\paragraph*{One parameter for each star.}
We use the following construction here and in Section~\ref{sec:slack}.
All parameters and weights in the construction are integers.
In an inclusion-minimal edge cover each edge has an end of cover
degree one, so the cover consists of disjoint stars. On a single edge either end
may be the center unless specified otherwise. Split off pairs of leaves
as needed, retaining $s\ge1$ leaves at each center. For $L\ge1$, each
split pair and each retained star forms a group with its own parameter
$0\le u<L$.
The edges to a split pair receive weights $u,L-1-u$.

To form the trial graph $J$, delete all star edges and add $s-1$ new pendant
edges at each center, primary at both ends. Use weights $W_e=L$ or
$0$ on nonstar edges according as they are selected in $J'$ or not.
With $a$ selected pendants give the retained star edges weights
\begin{equation}\label{eq:star}
 W_i=\left\lfloor\frac{aL+u+i}{s}\right\rfloor\quad(0\le i<s),
 \qquad \sum_i W_i=aL+u.
\end{equation}
Indeed, if $aL+u=qs+r$ with $0\le r<s$, exactly $r$ weights are $q+1$
and the rest are $q$. As the rank of the center label among the pendant thresholds,
$a$ is uniform on $\{0,\ldots,s-1\}$. It is independent of the trial
at each retained leaf since the star edge was deleted. For an independent
uniform $u$, $aL+u+i$ is uniform on $sL$ consecutive integers, and
hence $W_i\bmod L$ is uniform.

\paragraph*{Corrections on trees.}
Root a tree and give its vertices alternating signs $\eps_v=\pm1$.
Changes $b_v$ in the sums are realizable by edge changes precisely
when $\sum_v\eps_v b_v=0$.
Indeed, taking the signed sum on a subtree $T_v$ cancels internal edges and
forces the change on the parent edge of $v$ to be
\begin{equation}\label{eq:tree}
                   \eps_v\sum_{w\in T_v}\eps_w b_w .
\end{equation}
Conversely the changes telescope at each nonroot vertex and the
condition gives the root sum. We can pair any subset of the vertices
along edge-disjoint paths, leaving at most one unpaired. At each
vertex pair the candidates passed up from its children, including
the vertex itself if eligible. Pass up at most one unpaired vertex.

\paragraph*{The grid.}
Apply the star construction to $P$. For the final corrections extend
the whole cover, including the edges to split pairs, to a spanning
forest with one tree per component of $P$.

Fix positive integers $p=2m+1$ and $C_2$ as in Section~\ref{sec:pairs}.
Round $K$ up to a multiple of $p$, still called $K$, and take $L$
to be the least even integer with $pL\ge x+C_2$. Each cell of our $d\times L$ grid has $p$ places.
Fill the spare places with $D=pdL-n$ dummy vertices. Then
$C_2d\le D<(C_2+2p)d=o(L)$ since $d=o(x)$.
Use weight $2p$ outside $P$ and integer weights on $P$ of the form
\begin{equation}\label{eq:weights}
 K+2p+pW_e+z_e,\qquad -1\le W_e\le L+3,\qquad |z_e|\le p-1 .
\end{equation}
Initially set $z=0$. After division by $p$ the sum at $v$ is
$2d_v+(K/p)D_v+\sigma_W(v)$, where $W$ is supported on $P$.
Subtract $(K/p+2)d$ and reduce modulo $dL$ to obtain the cell $(i,j)$ by
\[
 a_v+\sigma_W(v)\equiv iL+j\pmod{dL},\qquad
 a_v=2(d_v-d)+(K/p)(D_v-d),\qquad 0\le i<d,\quad0\le j<L .
\]
We may absorb a fixed contribution to $\sigma_W(v)$ into $a_v$,
counting it only once, and translate all offsets by a common integer.
Our aim is to fill each cell and mark one of its vertices for a zero
correction. The next lemma gives the parity condition we need.

\begin{lemma}\label{lem:split}
Let $p=2m+1$ be a positive odd integer. Give the vertices of a forest
signs $+1,-1$ alternating along its edges. Partition these vertices
and any additional dummy vertices into cells of size $p$. Suppose one
vertex in each cell is marked and each tree has an even number of
unmarked vertices of each sign. Then we can assign the integers
$-m,\ldots,m$ once each in every cell, with zero at the marked vertex,
so that the values at the forest vertices are the incident sums of
integer edge weights $z_e$ satisfying $|z_e|\le 2m$.
\end{lemma}
\begin{proof}
For $m=0$ take $z=0$. Otherwise pair the unmarked vertices along
edge-disjoint paths separately for each sign in each tree. Pair the
unmarked dummies arbitrarily, since both the total number of unmarked
vertices and the number in the forest are even. For each pair join
the cells of its two members. This gives a $2m$-regular multigraph
on the cells, counting loops twice. Orient Euler tours and split each
vertex into outgoing and incoming copies. By Hall's theorem the resulting
$m$-regular bipartite multigraph decomposes into $m$ perfect matchings,
giving $m$ cycle covers of the original multigraph.

On cycle cover $j$ assign $+j$ to the member of each pair at the
tail and $-j$ to the one at the head, in either order for a loop.
With zero at the marked vertex, each cell uses $-m,\ldots,m$ once.
Discard the dummy changes. Each real pair has the same sign at both
ends, so its signed changes cancel. At most one pair of each sign
crosses any subtree boundary, hence \eqref{eq:tree} gives
$|z_e|\le2m$.
\end{proof}

Apply the lemma with $z_e=0$ off the forest. In \eqref{eq:weights}
equal initial sums lie in the same cell, while unequal ones differ
by at least $p>2m$. Thus the corrected sums are pairwise distinct.

\section{Choosing the stars}\label{sec:many}
Suppose $e_P(B)\ge\beta nd$. We need two families of stars in $P[B]$.
Single edges can put both ends in any common column. Two-edge stars
can advance a center of $P$-degree $d$ by one row without moving
its leaves out of their rows. In (F) the second edge may instead go
to $H$, leaving a single edge in $P[B]$.

\paragraph*{Two disjoint families.}
We first find $\Omega(n)$ disjoint candidates for the second family.
Call a candidate \emph{safe} if deleting its vertices from $P$
leaves no isolated vertex. We also require safety after shortening a two-edge candidate to either edge.

In (G) take a maximal collection of $z$ disjoint two-edge stars of the
required type in $P[B]$. Deleting them removes at most $9dz$ edges of $P[B]$.
By maximality, a surviving edge has an end of $P$-degree $d$
with no other surviving neighbor in $B$. Hence at most $n$ edges
survive, so $\beta nd\le9dz+n$. Safety follows from $d>3$.

In (F) there are $\Omega(n)$ vertices incident with edges of $P[B]$.
Exclude components of order at most four in $P$, and each vertex of
$B$ of original degree above $d$ together with its neighbors in $P[B]$.
This costs $o(n)$ vertices since $P$ has $o(n)$ components and
$P[B]$ has bounded degree. If a remaining $v$ has a neighbor in $H$,
take a single edge $vw$ in $P[B]$ with center $v$. This is safe even
for $d=2$, when the only other neighbor of $v$ lies in $H$ and
cannot be isolated.

Otherwise $v$ and all its neighbors have $P$-degree $d$. For $d=2$
take both neighbors. Failure of safety for the triple or a shortened
edge would give a $C_4$ or $K_3$ component, respectively.
For $d=3$ deleting $v$ and two neighbors can isolate only the third
neighbor, and only if it sees both chosen ones. Failure for every
choice would give a $K_4$ component. For $d\ge4$ every choice works.
Since $P[B]$ has bounded degree, we can greedily choose $\Omega(n)$
candidates disjoint in $B$.

Use half the candidates for the first family, shortening them to
single edges as needed. Keep the others with their chosen centers for the second. Select candidates
from both families independently with probability $\xi$. Say a star
hits $v$ if it meets $N_P(v)$ in $B$. Whenever at least
$t_v=\max(2,\lceil D_v/6\rceil)$ selected stars hit $v$, discard
them all. At most $D_v$ candidates hit $v$, so the expected number
discarded is at most
\[
 \sum_v D_v\binom{D_v}{t_v}\xi^{t_v}
 \le\sum_v D_v(6e\xi)^{t_v}=O(\xi^2 n),
\]
using $D_v\le6t_v$ and $6e\xi\le1/2$. For sufficiently small $\xi$,
Chernoff's and Markov's inequalities allow us to retain $\Omega(n)$
stars in each family. Temporarily remove their vertices in $B$.
By safety, a remaining vertex hit at most once still has a neighbor. A vertex
hit at least twice loses at most $3(t_v-1)<D_v/2$ neighbors. In (G)
a single hit removes at most $3\le D_v/2$ neighbors.

\paragraph*{Completing the cover.}
In (F) take any minimal edge cover of the remainder. In (G) let each
remaining vertex choose a remaining neighbor, with $v$ chosen at
most $\lceil2D_v/d\rceil$ times. Indeed uniform fractional
choices respect these capacities since each chooser has at least
$d/2$ options. Summing over any set of choosers gives Hall's
condition with capacities. Take a minimal cover among the chosen edges.

Restore the two families in $B$. At centers in $H$ and, in (F),
at all centers of $P$-degree above $d$, split off leaf pairs until
one or two leaves remain, as in Section~\ref{sec:table}. Each
group now has size at most
\[
      g=8\quad\text{in (G)},\qquad g=\max(8,3d)\quad\text{in (F)}.
\]
Indeed in (G) a center in $B$ has at most $1+\lceil2D_v/d\rceil\le7$
cover edges. Include the fixed contribution $L-1$ from each split
pair in its center's offset.

\paragraph*{Equalizing the offsets.}
In each tree of the spanning forest choose one representative of
each sign. Use the ends of a tree edge between groups if possible.
Otherwise the tree is a single star with at least two leaves, and
we use its center and a leaf. Set aside every group containing a
representative or a vertex with $d_v>d+b$, where $b=\lfloor\sqrt d\rfloor$
in (G) and $b=0$ in (F). By the component and excess bounds these
groups contain $o(n)$ vertices, including all centers from which we
split off pairs.

In (G) include each vertex independently in $T$ with probability
$3/\sqrt d$. Each vertex still under consideration has at least
$d-O(1)$ nonstar neighbors in $P$. By Chernoff's inequality the
probability that fewer than $b$ lie in $T$ is $o(1)$. Thus we can
take $|T|=o(n)$ with $o(n)$ such exceptions. Set aside all groups
meeting $T$ or containing an exception. For each remaining $v$ add
two to $W$ on $d+b-d_v$ nonstar edges of $P$ from $v$ to $T$,
keeping these edges in the trial. No edge receives two additions.
Count each addition in both offsets and subtract $2b$ from every
offset. Since $K=0$, the new offset at $v$ is
$2(d_v-d)+2(d+b-d_v)-2b=0$. In (F) the remaining vertices already
have $d_v=D_v=d$ and offset zero. Call the remaining groups
\emph{ordinary}.

Each family still has at least $\kappa n$ ordinary stars for some
$\kappa>0$, absolute in (G). Activate $r=\lfloor\delta_0 n\rfloor$
ordinary stars of the second family, with $\delta_0<\kappa$ chosen
below. Omit their pendants and defer their star weights. For each
active single edge fix $W=L/2$ on an edge from its center to $H$
and omit that edge from the trial. This edge lies outside the cover.
Count its contribution at the end in $H$ now and at the center when
deciding whether to move it. Call the ordinary inactive single-edge
stars \emph{main pairs}, excluding split pairs of leaves. Their
number $Q$ is at least $\kappa n$ by the first family.

\section{Filling the grid}\label{sec:pairs}
First we balance the rows by moving active centers. We must then
fill the columns without changing any row. The key is to keep the
main pairs in reserve. We use a few of them to arrange the zeros in
Lemma~\ref{lem:split} and to make the remaining demand in each column
even and constant across rows. Cycle covers then place all unused pairs.

Put $c=\kappa/32$ and $E=6g$. Choose an odd $p$ large enough that
\begin{equation}\label{eq:constants}
 7E/p<c/8,\qquad \delta_0=1/(40p)<\kappa .
\end{equation}
Finally take $C_2=2A+2$, with $A$ a positive integer chosen in
Step~2. In (G) all these constants are absolute.
Recall that $L\sim x/p$ and $\sqrt n=o(L)$.

\paragraph*{Step 1. Initial rows.}
Before sampling, fix the groups, orient all main pairs and
choose the primary incidences as follows. At each active
center all $d-2$ trial incidences are primary. In (F), vertices with $D_v>d$
may have lost edges to active centers. Make only their pendants
primary and omit these $o(n)$ vertices from the rank estimates. At every other original vertex take $d-1$ primary
incidences, including all pendants. Indeed leaves and unsplit
inactive centers have $D_v-1$ trial edges and at most $d-1$ pendants.
Split centers in (G) have at least
$D_v-1-\lceil2D_v/d\rceil\ge d-1$ nonstar edges and at most one
pendant. At omitted vertices $m_v\le2d$, and at new pendant vertices
$m_v=2$.

For ordinary inactive stars with $s\ge2$ restrict $u$ to $[0,L-g)$
so no leaf weight reaches $L$ in \eqref{eq:star}. Other ordinary
inactive groups may use $[0,L)$. With the contributions at active
centers deferred, each ordinary vertex starts in row $d_{J'}(v)\bmod d$.
Indeed, at an inactive center the pendants account for $aL$, leaving
$u<L$. The independent extra count translates the uniform primary
rank modulo $d$. Thus the row is uniform on $[0,d)$ except at active
centers, where all trial incidences are primary and the row is
uniform on $[0,d-1)$.

In a group set aside, the row is $(d_{J'}(v)+t_v)\bmod d$ with
$t_v=\lfloor(a_v+w)/L\rfloor$. Here $w$ is the star weight at a
leaf and $u$ at a center, since $aL$ from the selected pendants is
already counted. Before sampling, partition $[0,L)$ according to
the vector of these floors for all group members and all possible
$a$. Each coordinate takes at most two values. Restrict $u$ to a
largest part, of size $\Omega_g(L)$.

Only retained leaves can now have random shifts. Each uses just
its center and pendant variables, absent from its trial edges.
Each variable enters at most $g$ rules and each shift takes at most
$g$ values. Thus the two-sided bound in Lemma~\ref{lem:rank} applies with
$M=m_v=d-1$ for active centers and $M=m_v=d$ elsewhere, apart from
the omitted vertices.

\paragraph*{Step 2. Balancing the rows.}
Put one dummy in each row and divide the remaining $D-d$ as evenly
as possible between the extreme rows. For $1\le k<d$ let $y_k$ be the
excess over $kpL$ in rows $0,\ldots,k-1$ and let $r_k$ count the active
centers initially in row $k-1$. Moving $y_k$ of these centers to row
$k$ corrects just this prefix. We therefore need
\begin{equation}\label{eq:rows}
                      0\le y_k\le r_k\qquad (1\le k<d).
\end{equation}
Reverse the $d-1$ possible rows for active centers and the $d$ rows
for everyone else. The reversed prefix of length $d-k$ consists of
rows $k$ and above together with the $r_k$ centers, so its excess
is $r_k-y_k$. It suffices to bound both orders from below.

Replacing random row counts by uniform counts, a prefix of length
$k$ in either order has excess
\begin{align*}
 \frac{(n-r)k}d+\frac{rk}{d-1}+k+\frac{D-d}2-kpL+O(1)
 &=\frac{D-d}2+\frac kd\left(\frac r{d-1}-(D-d)\right)+O(1)\\
 &\ge Ad+\frac{\delta_0 xk}{2d}
\end{align*}
eventually, since $D=o(x)$ and $D\ge(2A+2)d$. In (F) take $A=1$.
There the error is $o(x)$ with high probability by Lemma~\ref{lem:rank},
including the $o(n)=o(x)$ omitted vertices. In (G), for $h\le k<2h$
the maximum absolute error has fourth moment $O((xh)^2)$ by the
same lemma on the first or last $\min(2h,M)$ positions of each
range. Summing over the two directions and dyadic $h$, the failure
probability is at most
\[
 O\left(\sum_{\substack{h=1,2,4,\ldots\\h<d}}
       \frac{(xh)^2}{(Ad+\delta_0 xh/(2d))^4}\right)
 =O\big((A\delta_0)^{-2}\big).
\]
Indeed with $z=\delta_0 xh/(2Ad^2)$ each summand is bounded by
$4(A\delta_0)^{-2}\min(z^2,z^{-2})$. As $z$ doubles, the minima
sum to at most $8/3$. Since $b_0=g=8$ in (G), the implied constant
is independent of $A$ and $L$. Fix $A$ large enough that the
failure probability is less than $1/2$.

\paragraph*{Step 3. The supply of pairs.}
Let $F_{ij}$ count the main pairs directed from row $i$ to row $j$. For a pair $vw$ expose all labels except $U_v,U_w$.
Row $i$ requires $U_v$ to lie in one of the $d$ spacings cut out by
the primary thresholds in $[0,1]$. Denote its length by $S_v(i)$,
and define $S_w(j)$ similarly. Since $vw$ was deleted, the conditional
probability of rows $(i,j)$ is $S_v(i)S_w(j)$. At each end the spacing index depends only on the extra count,
independent of the primary thresholds. The ordered thresholds have
constant joint density, so the spacing vector is uniform on the simplex
of $d$ nonnegative coordinates summing to one. Thus $\Prb(S_v(i)<1/(4d))=1-(1-1/(4d))^{d-1}\le1/4$,
and likewise at $w$. With probability at least $1/2$, both lengths
are at least $1/(4d)$, even if the threshold sets overlap. Hence
\[
                     \E F_{ij}\ge Q/(32d^2)\ge cx/d .
\]

A main pair uses $O(d)$ labels since both degrees are at most
$d+b$. Each label enters $O(d)$ pairs, so only $O(nd^2)$ ordered
pairs of distinct main pairs can be dependent. For two such pairs
the sum over $(i,j)$ of the indicator covariances is at most the
probability of obtaining the same ordered rows. By \eqref{eq:joint} on the four ends this is
$d^2O(d^{-4})=O(d^{-2})$. Including the $O(n)$ diagonal terms gives
$\E\sum_{ij}(F_{ij}-\E F_{ij})^2=O(n)$.

Write $R=F-\E F$. With high probability
\begin{equation}\label{eq:matrix}
 \sum_{ij} R_{ij}^2=o(x^2),\qquad
 \max_i\left(\left|\sum_j R_{ij}\right|
            +\left|\sum_j R_{ji}\right|\right)=o(x).
\end{equation}
The first bound follows by Markov's inequality since $n=o(x^2)$.
The row and column sums of $R$ are centered counts of tails and
heads. By Lemma~\ref{lem:rank} their maximum absolute value has
fourth moment $O(n^2)$, giving the second bound.

Uniformly per row the lemma also gives $o(L)$ vertices set aside,
at most $2r/d+o(x)$ active leaves and at most $r/(d-1)+o(x)$ active
centers before moving. In the other ordinary groups, fix a position
within a given type and size. If it occurs $f$ times, its count per
row is $f/d+o(x)$. For a retained leaf with prescribed pendant count
$a$ this becomes $f/(sd)+o(x)$. Indeed the pendant counts are
independent across stars, so $f/s+o(n)$ occurrences have this $a$
with high probability, and membership defined by $a$ is allowed by
Step~1. All estimates hold jointly with probability $1-o(1)$, and
\eqref{eq:rows} with probability at least $1/2$. Fix a common outcome
and move the required centers.

\paragraph*{Step 4. A flow criterion for one column.}
Giving a main pair weight $W=j$ puts both ends in column $j$
without changing rows. Suppose each row requests between $2b'$ and $6b'$
places, where $b'\ge1$ is an integer and the total demand is even.
Unused pairs suffice if in each row the demand plus the number of
main-pair ends already used is at most $cx/8$.

Split each row's demand as evenly as possible between tails $u_i$
and heads $v_i$, alternating the odd remainders so the totals agree.
All entries lie in $[b',3b']$. Write $F'_{ij}$ for unused counts
and $F'(S,T)=\sum_{i\in S,j\in T}F'_{ij}$, likewise for $F,R$.
Use a flow network with successive capacities $u_i,F'_{ij},v_j$.
By the max-flow min-cut theorem and integrality, it suffices to check
\[
             F'(S,T)\ge u(S)-v(T^c),\qquad u(S)=\sum_{i\in S}u_i,
\]
for all sets $S,T$ of left and right rows, with $v(T^c)$ defined
similarly. For a positive right side transpose if necessary so
$|S|\le|T|$, using $u(S)-v(T^c)=v(T)-u(S^c)$. Then
$|T^c|<3|S|$ and hence $|T|>d/4$. Subtracting the complementary
rectangle from a sum of full rows in \eqref{eq:matrix} gives
\[
 |R(S,T)|\le o(x)|S|+
 \sqrt{|S||T^c|\sum_{ij}R_{ij}^2}=o(x|S|).
\]
Use full columns in the transposed case. Hence
$F(S,T)\ge(cx/4-o(x))|S|$. The used tails in $S$ and $u(S)$
together account for at most $cx|S|/8$, so $F'(S,T)\ge u(S)$.
After transposition the same argument uses heads.

\paragraph*{Step 5. Reserving the zeros.}
For each sign class of each tree we reserve a distinct cell where
we can mark either its representative or a partner. We must arrange
that every real partner belongs to a later class.

Let $h_i$ count representatives in row $i$ and put
$b'=\max_i(h_i-1)_+=o(L)$. If $b'>0$, apply Step~4 with $u_i=v_i=b'$,
possible since $2b'=o(x)$. We only select pairs, so the demand need
not fit in one cell. Designate $(h_i-1)_+$ selected tails per row
and release the other pairs. This reserves at most $2b'=o(L)$ ends
per row including heads. Only designated tails can serve as real partners.
Reserve a dummy in each row containing representatives.

In each row with $h>0$ remaining representatives keep one dummy
and $h-1$ tails from the remaining classes. If the $t>0$ remaining classes have representatives
in $\ell$ rows, there are only $t-\ell$ tails. Some class therefore
contains none of them. Give its representative a tail from its row
if $h>1$, and the dummy otherwise. Delete the class and its assigned
partner. This preserves the rule in every row. Since the deleted
class contains no remaining tail, each real partner belongs to a later class.

Place the groups set aside one at a time, each with its partners.
A dummy follows its representative, and a real partner brings both
ends of its pair into the representative's column. Avoid previously
used cells. Only $o(L)$ per row are forbidden by Step~3 and the bound
on reserved ends. Each forbidden column excludes at most $g$ choices
of $u$ per vertex, since the column is a translate of $\pm u$ or of
\eqref{eq:star}, with at most $s$ preimages for fixed $a$. Partners
follow their representatives, so only $o(L)$ of the $\Omega_g(L)$
choices are lost.

If both representatives lie in one group, their tree is a single
star with $s\ge2$. Avoid equality of their columns as well.
Their difference modulo $L$ is a constant plus
$u-\lfloor(aL+u+i)/s\rfloor$, a nondecreasing function of range
width less than $L$ taking each value at most twice.
Other coincidences are harmless since the group with companions has
size at most $g+4\le2g$. Keep one unused dummy for Step~7, possible
since $D>d$. Put the other unused dummies in fresh cells in their
assigned rows, using $D=o(L)$.

\paragraph*{Step 6. Placing the other stars.}
At a moving center choose the free star weights independently
and uniformly in $[L/2,L)$, and at every other active center in
$[0,L/2)$. For a single edge the second weight is fixed at $L/2$.
The total is below $2L$ and reaches $L$ precisely at moving centers.
Leaves keep their rows. Exposing all but one
relevant weight shows that each vertex lands in a given column
with probability at most $2/L$. Since at most two rows supply centers to any row, the
expected active contribution per cell is at most
\[
 \frac2L\left(\frac{2r}d+\frac{2r}{d-1}+o(x)\right)
             \le 12\delta_0p+o(1)<1 .
\]

For the remaining ordinary groups except main pairs, take $u$
uniform in $[0,L)$ for split pairs and in $[0,L-g)$ for stars.
Their expected contribution to $(i,j)$ is $c_j+o(1)$ uniformly, where
\[
                   c_j\le\frac{n-2Q}{d(L-g)}\le(1-\kappa)p .
\]
Indeed define $c_j$ by replacing the row counts in each position
by $f/d$, or $f/(sd)$ for a retained leaf with specified $a$, as
in Step~3. The preimage bound gives an error per cell of
$o(x)O_g(1/L)=o(1)$. This replacement gives the same distribution
in all rows, with a uniform pendant count for leaves. Before
restricting $u$, each position was uniform modulo $L$ by
\eqref{eq:star}, so each column now has probability at most $1/(L-g)$.

Round these distributions together with those of the active stars
by the method of Beck and Fiala~\cite{BF}. Each option specifies all
weights of one group and has nonnegative cell coefficients summing
to at most $g$. With $f$ positive options left in undecided groups,
preserve the group sums of probabilities and the loads of cells
whose remaining coefficient sum exceeds $2g$. These impose at most
$f/2$ group equations and fewer than $f/2$ cell equations.
Move in a nonzero null direction until an option vanishes, fixing
forced choices. Once a cell equation is dropped, its load can change
by at most $2g$, since each option probability stays in $[0,1]$.

Step~5 places at most $2g$ vertices per cell. With the $2g$
rounding error and the active contribution, the vacancy count
differs from $p-c_j$ by at most $4g+1+o(1)<E$. In each cell of column $j$ reserve the largest even
number $b_j\le p-c_j-5E$ of places, positive by \eqref{eq:constants}.
Between $4E$ and $7E$ places per cell remain free.

\paragraph*{Step 7. Parity and completion.}
Choose one end of each unused main pair and pair the chosen vertices
along edge-disjoint tree paths, leaving at most one over per tree.
There are $(Q-o(n))/2>L$ paths since partners use $o(L)$ ends
per row, there are $o(n)$ trees and $\kappa p>1792E$.

One path fills $1,2,1$ places in columns $j,j+1,j+2$. Add
alternating $+1,-1$ to $W$ along the path. Use the two endpoint pairs
for $j,j+1$ and $j+1,j+2$, respectively. For columns $k,k+1$ give
the pair initial weight $k$ if its chosen end gains one, $k+1$
otherwise. Its mate is never a path endpoint. Internal changes cancel
even if a path uses the pair edge itself, so both ends stay in their
rows. These changes are superimposed on all initial weights, including
those assigned later. Each edge changes at most once.

For $j=0,\ldots,L-3$ use a fresh path if the remaining unreserved
total in column $j$ is odd. Earlier columns stay fixed. The total
number of unreserved vacancies is odd, since the unused pairs
supply two ends each, one dummy remains and all reservations are
even. Put the dummy in its assigned row in the odd one of the last
two columns. No column has lost more than $1+2+1+1=5$ places.
All unreserved column totals are now even, with between $4E-5$
and $7E$ places per cell. Fill them by Step~4 with $b'=2E-3$,
since $[4E-5,7E]\subseteq[2b',6b']$.
Paths and these requests together use at most $7EL$ ends per row,
and $7EL+o(L)<cx/8$ even including partners. Each assigned pair
takes its column as initial weight.

Each row still has $pL$ vertices by Step~2, with $pL-\sum_j b_j$
placed. Thus the unused pairs form a regular multigraph on the rows
of degree $\sum_j b_j$, counting loops twice. Decompose it as in
Lemma~\ref{lem:split} and assign $b_j/2$ cycle covers to column $j$
with initial weight $j$.

Mark one vertex arbitrarily in each cell except those reserved for
representatives. Process the classes in the order of Step~5. Mark
the representative if its class has an odd number still unmarked
and its partner otherwise. Each real partner belongs to a later
class, so the number left unmarked in the current class is even
and no later choice can change it.

Lemma~\ref{lem:split} gives the final corrections. Before path
changes $0\le W_e\le L+2$, including each addition on an edge to $T$
just once. Thus \eqref{eq:weights} holds. Each edge of $P$ has
weight between $K+1$ and $K+pL+6p$, so all sums exceed $dK$.
Since rounding raised $K$ by less than $p$ and $pL<x+C_2+2p$,
the largest weight is below $K+x+C_2+9p$ for the original $K$.

\section{Filling an interval from its two ends}\label{sec:few}
Let $P$ be as in Section~\ref{sec:table}, with $d\ge2$. When most of
its edges meet a small set $Y$, we use these edges to fill an interval
from both ends, keeping the sums on $Y$ above it.

Suppose $V(G)=Y\sqcup Z\sqcup U$, where $|Y|+|Z|\le n/80$ and
\[
 d_P(y,U)\ge100d\quad(y\in Y),\qquad
 d_P(v,Y)\ge0.9d,\quad d_v\le n/100\quad(v\in U).
\]
We claim that
\begin{equation}\label{eq:single}
 s(G)\le 1+L,\qquad L=\lceil(n-|Y|-1)/d\rceil .
\end{equation}
In fact, for any integer $K\ge0$ we construct distinct sums above $dK$
with weights at most $1+K+L$. Start with $1+K$ on $P$ and one elsewhere,
and allow additions in $[0,L]$ on $P$ only. Subtract $dK$ from all sums
throughout, leaving initial values $d_v+K(D_v-d)>0$. Each $v\in U$
has a neighbor of $P$-degree above $d$, so $D_v=d$ by minimality and
its initial sum is $d_v$. Since $U,Y\ne\varnothing$, we have
$n\ge100d\ge200$ and $0.98n\le dL\le1.01n$.

\paragraph*{Reserving neighbors.}
Put $S=Y\cup Z$. In $P$ mark $k=100d$ neighbors in $U$ for each
$y\in Y$, and $k=d$ arbitrary neighbors for each $z\in Z$.
Form $A$ by taking each vertex of $U$ independently with probability
$1/8$, then enlarge it until each marked set has at least $\max(2,k/10)$
vertices in $A\cup S$. The initial count dominates
$X\sim{\rm Bin}(k,1/8)$ since vertices in $S$ count automatically.
Allowing for rounding, the expected number added is at most
\[
 2+\E(k/10-X)_+\le 2+\frac{\Var X}{4(k/8-k/10)}<4
\]
vertices per set, by $(z-a)_+\le z^2/(4a)$ for $a>0$.
Fix such an $A$ of size at most $n/8+4|S|\le7n/40$.

\paragraph*{The two ends.}
Order $U\setminus A$ by degree in $G$ and split it as evenly as possible
into a lower and an upper part, each of size at least $0.4n$.
Let $a$ be the largest degree in the lower part.
Put $I=a+[0,dL]$ and $m=\lfloor dL/4\rfloor$.
For $k=0,\ldots,m-1$, choose an unused lower vertex for $a+k$ and then
an unused upper vertex for $a+dL-k$. Allow at most $q=\lfloor k/L\rfloor$
previously chosen $P$-neighbors in the opposite part. Each of the at
most $k+1$ earlier choices there has at most $d/10$ neighbors outside
$Y$ in $P$. Hence at most $(k+1)d/(10(q+1))\le dL/10$ vertices are
forbidden, and $m+dL/10<0.4n$.

Leave edges to $Y$ free. On each other free edge of $P$ at the
chosen vertex set the addition to zero in the lower part and to
$L$ in the upper part. Earlier choices in the same part agree with
this rule. Varying the additions on edges to $Y$, we get a minimum
of at most $a+qL\le a+k$ and a maximum of at least $0.9dL>a+m$
at a lower vertex.
At an upper vertex the maximum is at least $a+dL-qL\ge a+dL-k$ and
the minimum at most $n/100+0.1dL<a+dL-m$. Each intermediate integer is attainable.

\paragraph*{The middle.}
Set all free additions initially to zero. Separate the sums on $Z$
using only the edges of $P[S\cup A]$ incident with $Z$, all still free.
In this graph each $z\in Z$ has degree at least $d'=\max(2,\lceil d/10\rceil)$.
Use the integer consequence of \eqref{eq:exchange} with $S_0=Z$ and no
targets. The additions are at most $\lceil8|Z|/d'\rceil\le L$ since
$80|Z|\le n-80|Y|$ and $Y\ne\varnothing$. Fix all additions except
those on edges between $U$ and $Y$.

Delete from $I$ the sums used by $Z$, then discard middle positions
until $|U|$ positions remain. Indeed $dL+1\ge n-|Y|$ and $2m<|U|$.
Realize the surviving end positions at their chosen vertices by
integer additions on the edges to $Y$. Assign the other vertices of
$U$, including those whose end positions were deleted, bijectively
to the remaining middle positions. At each such vertex the fixed
additions total at most $dL/10$, so the amount needed on edges to $Y$ lies in
\[
 [m-n/100-dL/10,dL-m+n/100]\subseteq[0.13dL,0.77dL],
\]
using $(n/100+1)/(dL)<0.02$. Use integer additions except at
vertices of $A$, all assigned middle positions. At each of these, divide the amount
equally among the $0.9d$ to $d$ edges to $Y$, giving additions in
$[0.13L,0.86L]$.

\paragraph*{The large sums.}
Apply \eqref{eq:exchange} on $A\cup S$ with just the $A$--$Y$ edges
adjustable, leaving $Z$ isolated. Prescribe the current sums on $A$
and take $S_0=S$, $\tau=1/d$. On $A$ both $h$ and $r$ are the negatives
of their neighbor averages. For a swap involving $y\in Y$, each
neighbor of $y$ in $A$ of adjustable degree $s$ contributes $2$ to
the energy if adjacent to both swapped vertices, and otherwise
$(1-1/s)^2+(s-1)/s^2=1-1/s$. There are at least $10d$ such neighbors
by construction, all with $s\ge\lceil0.9d\rceil\ge2$.
Thus every gap in $S$ involving $Y$ is at least $10d/(4d)=5/2$.

The adjustable sums on $A$ are integral since the targets and the
fixed contributions are integral. Round by Lemma~\ref{lem:round}
preserving these sums. The gaps involving $Y$ within $S$ stay positive
and the sums on $Z$ are unchanged. Since $h$ takes values in
$[0,|S|/d]$ on $S$, the change per edge including rounding is at most
$|S|/d+1<L/40$, using $|S|+d\le n/80+n/100$. Thus all additions lie
in $[0,L]$ and every sum on $Y$ exceeds
$10d(0.13-1/40)L>1.02n\ge\max I$. Restoring $dK$ gives the claimed
weighting, in particular \eqref{eq:single} for $K=0$.

\paragraph*{Finding the partition.}
Now start with any $S\subseteq V(G)$. Put $W=V(G)\setminus S$ and
$W_0=\{v\in W:d_v\le n/100\}$. Choose $Y\subseteq S$ and $U\subseteq W_0$
maximizing $F=e_P(U,Y)-0.9d|U|-100d|Y|$. Deleting a vertex of $U$
or $Y$ gives the two degree conditions, whence $D_v=d$ on $U$.
Comparing with $Y=S$, $U=W_0$ and summing
$d_P(v,S)\ge d-d_P(v,W)$ over $W_0$ gives
\[
 d|U|/10\ge F\ge d|W_0|/10-2e_P(W)-100d|S|.
\]
With $Z=V(G)\setminus(U\cup Y)$ this yields
\[
 |Y|+|Z|\le1001|S|+20e_P(W)/d+|W\setminus W_0|.
\]
In both (G) and (F) only $o(n)$ vertices have $d_v\ge2d$, by the
excess bound in (G) and the bound on $h$ in (F). Take $S=H$, so
$W=B$. Eventually $n/100\ge2d$, giving $|H|+|W\setminus W_0|=o(n)$.
If $e_P(B)<\beta nd$ we obtain
$|Y|+|Z|\le20\beta n+o(n)=n/100+o(n)<n/80$, as required.

\section{Many vertices above the minimum degree}\label{sec:slack}
For fixed $d$, a positive proportion of vertices of degree above $d$
leaves spare places in each cell. We can then dispense with the parity
conditions of Lemma~\ref{lem:split}. Instead we divide a tree traversal
into short blocks and make the signed corrections sum to zero on each
block. This keeps the correction across every tree edge small.

\begin{lemma}\label{lem:blocks}
Fix $0<\alpha<1$ and let $p=2m+1$ be sufficiently large in terms
of $\alpha$. Partition a finite set with signs $\eps_v=\pm1$ in two
ways, into cells of size at most $(1-\alpha)p$ and into blocks of
sizes $3,4,5$. One can choose integers $y_v\in[-m,m]$ summing to zero
on each block with the $\eps_v y_v$ distinct in each cell.
\end{lemma}
\begin{proof}
\emph{A distribution on one block.}
Weight each zero-sum integer triple in $[-m,m]^3$ by its largest
absolute entry. For first entry $t\ge0$ the second ranges from $-t$
to $0$ for weight $t$, and equals $-s$ or $s-t$ for weight $s>t$.
Thus for first entry $t$ or, by symmetry, $-t$, the total weight is
\[
 t(t+1)+2\sum_{s=t+1}^m s=m(m+1).
\]
Each coordinate is thus uniform after normalization. Two entries
determine the third, so a prescribed pair has probability at most
$1/(p(m+1))=O(p^{-2})$. Replace one entry $u$ by the first two
entries of a fresh triple conditional on the third being $-u$.
This preserves the sum. Since $u$ is uniform, the new pair has the
original two-coordinate law. Given the old tuple, each new entry
takes any one value with probability at most $1/(m+1)$, giving the
pair bound also with any old entry. Repeat once for blocks of size five.

\emph{One matching for all blocks.}
We use Delcourt and Postle~\cite[Theorem~2.6]{DP} with rank six and
codegree parameter $1/6$. For fixed $\gamma>0$ and large $D$, a
multihypergraph of rank at most six in which every edge meets $A$
exactly once has a matching covering $A$ if degrees on $A$ are at
least $(1+\gamma)D$, degrees off $A$ at most $D$ and pair codegrees
at most $D^{5/6}$. Indeed, their required surplus $D^{-c}$ is below
$\gamma$ for large $D$. All counts include multiplicities.

Take one vertex in $A$ for each block and one outside $A$ for each
\emph{slot}, a cell paired with a value in $[-m,m]$. An element $v$
uses the slot for its cell and $\eps_v y_v$. Discard tuples using a
slot twice. In each block they have probability $O(1/p)$ by the pair
bound summed over $p$ signed values and at most ten pairs.
Put $M=p^5$. For each remaining ordered tuple of probability $q$,
insert $\lfloor Mq\rfloor$ copies of the edge consisting of its block
and slots, recording the tuple on each copy. The last entry is forced,
so at most $p^4$ tuples are rounded per block. Each block thus has
degree at least $(1-O(1/p))M$. By uniform marginals each slot has
degree at most $(1-\alpha)pM/p=(1-\alpha)M$.

Two blocks have codegree zero, a block and a slot at most $5M/p$.
Two distinct slots have codegree $O(M/p)$, as at most $p$ blocks
meet the first cell and each contributes $O(M/p^2)$ by the pair bound. Put
$D=\lceil(1-\alpha/2)M\rceil$ and $\gamma=\alpha/4$. Since
$(1+\gamma)(1-\alpha/2)<1$ and $M/p=p^4=o(D^{5/6})$, the theorem
applies for large $p$. Its matching chooses a tuple for each block
without using any slot twice, as required.
\end{proof}

\paragraph*{Filling cells below capacity.}
Suppose $d$ is fixed and $h\ge\gamma n$ for some constant $0<\gamma\le1$.
Put $q_v=\min(d_v,d+1)$ and $\eta=\gamma/(4(d+1))$, so
$\sum_v1/q_v=x-h/[d(d+1)]\le(1-4\eta)x$.
Fix an integer $L>12/\eta$ and take an odd integer $p=2m+1$ nearest
to $(1-\eta)x/L$. Start with $w(e)=p(\lceil K/p\rceil+6+W_e)$.
Divide each vertex sum by $p$ and reduce modulo $(d+2)L$.
The residue $iL+j$, $0\le j<L$, puts the vertex in cell $(i,j)$.

Apply the star construction of Section~\ref{sec:table} to a minimal
edge cover of $G$. Split off pairs of leaves until every center has
at most $d+2$ leaves. A split center retains $d+1$ or $d+2$ leaves.
Take as many primary incidences as possible up to $d+1$, including
all pendants. Leaves and unsplit centers have $d_v-1$ trial incidences,
while split centers have at least $d$ pendants. Now omit edges with
two extra incidences, setting $W_e=0$ there. Primary counts are unchanged.

Independently of the trial, give each group an independent uniform
parameter in $\{0,\ldots,L-1\}$. Let $R_v,E_v$ count the selected primary and extra
incidences. Then $\sigma_w(v)/p=c_v+L(R_v+E_v)+z_v$, where $c_v$
includes all fixed terms, in particular $L-1$ per split pair at its
center. At a center $z_v=u$ since $LR_v$ includes $aL$ in
\eqref{eq:star}. At a leaf $z_v$ is its star edge weight $W_e$.
In both cases $z_v$ is uniform modulo $L$.

Let $m_v-1$ count all primary incidences at $v$, so $q_v\le m_v\le d+2$.
The inputs for $R_v$ are disjoint from those for $(E_v,z_v)$.
Indeed the opposite incidences use distinct labels by simplicity,
and no extra incidence at $v$ uses $U_v$. At a center or split leaf,
$z_v$ depends only on $u$. At a retained leaf, the deleted star edge
keeps the center and pendant labels out of its trial.
Thus, conditional on $(E_v,z_v)$, the column is fixed
and $R_v$ is uniform on $m_v$ ranks giving different rows. As the column is uniform, the probability
of any given cell is at most $1/(Lm_v)\le1/(Lq_v)$, so its expected
size is at most $(1-4\eta)x/L$.

Each trial edge has a primary end, so there are $O_d(n)$ inputs.
Changing a label affects at most $d+1$ trial edges and one retained
star, and a parameter affects only its group. Thus each input affects
$O_d(1)$ sums. Since $(1-2\eta)p-(1-4\eta)x/L=\Omega(n)$ and there
are only $(d+2)L$ cells, McDiarmid's inequality~\cite{McD} gives
fewer than $(1-2\eta)p$ vertices in every cell with high probability.

\paragraph*{Correcting the sums.}
In each component take a rooted spanning tree and list the vertices
in preorder. Split the list into blocks of sizes $3,4,5$. This is
possible for every order at least three by removing triples until
three to five vertices remain. Apply Lemma~\ref{lem:blocks} once to
all cells and blocks with $\alpha=2\eta$ and alternating tree signs.
The changes $\eps_v y_v$ have signed sum zero on each block, hence
on each tree. Each rooted subtree is an interval of the list, so at
most its first and last blocks contribute to the signed sum in
\eqref{eq:tree}. Thus each tree edge changes by at most $10m<5p$.
Equal sums lie in one cell and receive distinct corrections.
Unequal sums differ by at least $p>2m$. Since $0\le W_e\le L$, the final weights
lie in $(K,K+p(L+12)]\subseteq(K,K+x]$ for large $n$, as
$p\le(1-\eta)x/L+1$ and $(1-\eta)(1+12/L)<1$.

\clearpage
\section{Regular components of fixed degree}\label{sec:regular}
Fix $d\ge2$. For $d$-regular graphs with at most $16d$ components,
the grid gives $s(G)\le n/d+C_d$ for some $C_d\ge0$. Indeed, a sequence
with $s(G)-n/d\to\infty$ would satisfy (F) with $P=G$ and
$e_P(B)=nd/2$, contradicting Section~\ref{sec:pairs}.

Otherwise split the $16d$ largest components into two groups of $8d$.
Give group $i$, of order $n_i$, an irregular weighting with weights
at most $K_i=\lceil n_i/d+C_d\rceil$. Put $m=n-n_1-n_2$ and
$K=K_1+K_2+\lceil m/d\rceil$. Replace $w$ by $K+1-w$ in the second
group. Its sums remain distinct and are at least
$d(K+1-K_2)\ge dK_1+m+d$, while those of the first group are at most $dK_1$.

Partition $[dK_1+1,dK_1+m]$ into consecutive blocks of the remaining
component orders, with $dK_1+m+1$ to spare. Work from left to right.
If the current block has odd sum, swap its last entry with the first
of the next block, or with the spare at the final step. Only the first
entry of the current block can have changed so far. The swap thus
exchanges consecutive integers and makes the sum even. Only the
ends can change, by $-1$ and $+1$ respectively.

\paragraph*{Assigning targets.}
In a component of order $a$, give a rooted spanning tree alternating
signs. Pair all but at most one vertex of each sign along paths
that are edge-disjoint within that sign class. Assign each pair two
entries symmetric about the original block midpoint $b$, working
inwards and leaving the central entries for unpaired vertices.
Apply the end changes to the outermost pair.

In a bipartite component the sign classes have equal size by
regularity. Subtracting $b$ thus leaves the signed total unchanged.
Each pair contributes zero apart from the end changes, whose net
contribution is at most one in absolute value. If two vertices remain,
they have opposite signs. Order their consecutive central entries
so the signed total has magnitude at most one. It is then zero by
parity, since the block total is even.

\paragraph*{Realizing the targets.}
Round the constant weighting $b/d$ by Lemma~\ref{lem:round} with
$B=\varnothing$. Subtract the rounded sums from the targets. On each
rooted subtree the signed sum of the residuals has magnitude at most
$3a$. Indeed, relative to $b$, at most one pair per sign crosses
the boundary, contributing at most $a-1$ in total. The central entries
and end changes cost at most three, and rounding at most $a$.

The signed residual sum $Z$ on the component is even, since both
the targets and the rounded sums have even total. In the bipartite
case $Z=0$ since each edge has opposite signs at its ends and
the signed target sum vanishes. Otherwise an edge off the tree joins vertices
of the same sign $\eps$. Adding $\eps Z/2$ to its weight cancels $Z$
and changes each subtree sum by at most $|Z|\le3a$.
Thus \eqref{eq:tree} gives tree corrections of magnitude at most $6a$.
Every weight in this component is within $6a+1$ of $b/d$.
Now $K_1<b/d<K-K_2$, and $K_i\ge8a$ since each group contains
$8d$ components of order at least $a$. Hence all weights lie in
$[1,K]$, with $K\le n/d+2C_d+3$.

\paragraph*{Completion of the proof of Theorem~\ref{thm:main}.}
Recall the subsequence chosen in Section~\ref{sec:table}. If $d$ is fixed, the
removed components have distinct sums at most $dK$, with
$K\le(N-n)/d+O_d(1)$. If $d\to\infty$, nothing was removed and $K=0$.
On the remaining graph Sections~\ref{sec:table}--\ref{sec:slack} give
distinct sums above $dK$ with weights at most $K+n/d+O(1)$.
Thus $s(G_0)-N/d$ is bounded on this subsequence, contradicting its
divergence. This proves the existence of a single absolute constant.\hfill$\square$

\clearpage
\section{Three conjectures}\label{sec:sharp}
Let $G$ be as in Theorem~\ref{thm:main}. Write $tK_3$ for $t$ disjoint
triangles. Let $\mathcal E$ consist of the graphs
\[
 tK_3\quad(t\ge1,\ t\not\equiv1\pmod4),\qquad
 K_{m,m}\quad(m\ge3\text{ odd}),\qquad
 C_4\sqcup(4j+2)K_3\quad(j\ge0).
\]
Each graph in $\mathcal E$ satisfies $s(G)=\lceil n/\delta\rceil+2$.
For the first family see the proof of Theorem~3.3 and the subsequent lemma
in~\cite[p.~234]{FSJL}. As the lemma specifies, $s(tK_3)=\lceil3t/2\rceil+1$
precisely for $t\equiv1\pmod4$.
The second case is due to Chartrand et al.~\cite{Char} and Gy\'arf\'as~\cite{Gyarfas}.

The third family attains the bound in~\cite[Theorem~3.4]{FSJL}.
Put $k=n/2+2=6j+7$. Increase all weights in an optimal weighting of
$(4j+2)K_3$ by two. The maximum rises from $k-2$ to $k$ and the least sum
is now at least seven, since each triangle uses distinct weights.
Cyclic weights $1,1,2,3$ on $C_4$ give $2,3,4,5$.

With weights at most $k-1$, the $n=2k-4$ distinct sums would omit one integer
from $[2,2k-2]$. It must be odd, since the interval has odd sum $k(2k-3)$
and each edge is counted twice. Both extremes therefore occur.
Each requires two equal weights, so both lie on $C_4$. They cannot
share an edge and hence occur at opposite vertices. The other two
vertices both have sum $1+(k-1)=k$, a contradiction.

We know of no graph outside $\mathcal E$ with $s(G)>\lceil n/\delta\rceil+1$.

\begin{conjecture}[Integer weights]\label{conj:ord}
If $G\notin\mathcal E$, then $s(G)\le\lceil n/\delta\rceil+1$.
\end{conjecture}

Since $s(3K_3)=7$, even regular graphs require $C\ge5/2$. On $\mathcal E$,
$\lceil n/\delta\rceil-n/\delta\le1/2$. Thus Conjecture~\ref{conj:ord} would
make $5/2$ optimal in both Theorem~\ref{thm:main} and Corollary~\ref{cor:FL}.

For the list version~\cite{SS}, let $s_\ell(G)$ be the least $k$ such that
whenever each edge has a list of $k$ distinct real numbers, an irregular
weighting can be chosen from the lists. For $s_\ell^*(G)$ we require that
for each list assignment and each $f:V(G)\to\mathbb R$ there be a choice
of $w$ making the sums $f(v)+\sigma_w(v)$ distinct. Thus
$s(G)\le s_\ell(G)\le s_\ell^*(G)$.

\begin{conjecture}[Real lists]\label{conj:list}
If $G\notin\mathcal E$, then $s_\ell(G)\le\lceil n/\delta\rceil+1$.
\end{conjecture}
\begin{conjecture}[Real lists with vertex offsets]\label{conj:weighted}
If $G\notin\mathcal E$, then $s_\ell^*(G)\le\lceil n/\delta\rceil+1$.
\end{conjecture}

Conjectures~\ref{conj:list} and~\ref{conj:weighted} are global analogues
of the list 1-2-3 and $(1,3)$-choosability conjectures, respectively
(see~\cite{Claude,Davis,KK,WY} for the local results and related permanent
theorems). When $\delta\ge n/2$ the proposed list size is three.

For $d$-regular $G\notin\mathcal E$ with $n\not\equiv1\pmod d$,
$1+\lceil(n-1)/d\rceil=\lceil n/d\rceil+1$. The counting bound and
the conjectures would then determine all three parameters exactly.

\section*{Declarations}
\noindent\textbf{Author contribution.} Kecai Deng, the sole author, chose the problems and directed the research.

\smallskip\noindent\textbf{Funding.} This work was supported in part by the Natural Science Foundation of Fujian Province
(No.~2026J001751), the Fundamental Research Funds for the Central Universities (No.~ZQN-904)
and the National Natural Science Foundation of China (No.~11701195).

\noindent\textbf{Conflict of interest.} The author declares no conflict of interest.

\noindent\textbf{Data availability.} No datasets were generated or analysed in this study.

\smallskip\noindent\textbf{AI use declaration.} The author used ChatGPT (OpenAI) to develop proofs and check references. The author takes full responsibility for the paper.

\end{document}